\documentclass[11pt]{amsart}
\usepackage{amsmath,amssymb,amsthm,mathrsfs}
\usepackage{booktabs}
\usepackage{amscd}
\usepackage{hyperref}
\DeclareMathAlphabet{\mathpzc}{OT1}{pzc}{m}{it}
\usepackage{xcolor}
\theoremstyle{plain}
\newtheorem{thm}{Theorem}
\numberwithin{thm}{section}
\newtheorem{prop}[thm]{Proposition}
\newtheorem{lem}[thm]{Lemma}
\newtheorem{cor}[thm]{Corollary}
\theoremstyle{definition}
\newtheorem{dfn}[thm]{Definition}

\newtheorem{conj}[thm]{Conjecture}

\numberwithin{equation}{section}

\def\ggp#1#2{\left[\kern-3.2pt\left[{#1\atop #2}\right]\kern-3.2pt\right]}

\def\Z{\mathbb{Z}}

\def\N{\mathbb{N}}
\def\<{\langle}
\def\>{\rangle}
\def\A{\mathcal{A}}

\keywords{Coxeter groups; Iwahori-Hecke algebras; standard bases}

\begin{document}

\title{The optimal bound of Lusztig's $a$-functions for Coxeter groups of finite rank}
\author{Jun Hu}
\address{Key Laboratory of Algebraic Lie Theory and Analysis of Ministry of Education,
School of Mathematics and Statistics, Beijing Institute of Technology, Beijing, 100081, P.R. China}

\email{junhu404@bit.edu.cn}

\author{Shubin Xue}
\address{School of Mathematics and Statistics, Beijing Institute of Technology, Beijing, 100081, P.R. China}
\email{1120220408@bit.edu.cn}

\date{}
\thanks{
{\null}\,\,\,\, (Corresponding author) Jun Hu,\quad E-mail: junhu404@bit.edu.cn}

\begin{abstract} Let $(W,S)$ be a Coxeter group with $S$ finite. Let $L: W\rightarrow\N$ be a positive weight function on $(W,S)$. Lusztig conjectured that the $a$-function of $(W,S,L)$ is bounded. Moreover, he conjectured in \cite[Conjecture~13.4]{L03} that $N_L(W):=\max_{\substack{I\subseteq S\\ \text{$W_I$ is finite}}}\{L(w_{0,I})\}$ bounds the degrees of the structure constants of the standard basis of the Hecke algebra of $(W,S,L)$, where $w_{0,I}$ is the unique longest element in $W_I$. Recently, Chen and Hu \cite{CH} proved that $(W,S,L)$ is bounded by an integer $N'_L(W)$ which may be larger than $N_L(W)$. In this paper we prove Lusztig's conjecture without using Chen and Hu's main result in \cite{CH}. We also show that $N_L(W)$ is the optimal bound for the $a$-function of $(W,S,L)$.
\end{abstract}

\maketitle

\tableofcontents

\section{Introduction}

Let $(W,S)$ be a Coxeter group. Throughout this paper, we assume that $S$ is finite and say $W$ is of finite rank. Let $L: W\rightarrow\N$ be a positive weight function, which means $L(s)>0$ for any $s\in S$ and $L(xy)=L(x)+L(y)$ for any $x,y\in W$ such that $\ell(xy)=\ell(x)+\ell(y)$, where $\ell(-)$ is the length function on $W$. Let $v$ be an indeterminate over $\Z$ and $\mathcal{A}:=\Z[v,v^{-1}]$.

\begin{dfn}\label{hecke} The Iwahori-Hecke algebra $\mathcal{H}$ associated to $(W,S,L)$ is a free $\A$-module with standard basis $\{T_w\mid w\in W\}$ and the multiplication is given by $$
\begin{aligned}
T_xT_y=T_{xy}, \qquad& \text{if $\ell(xy)=\ell(x)+\ell(y)$;}\\
T_s^2=(v^{L(s)}-v^{-L(s)})T_s+T_e, \qquad &\text{if $s\in S$,}
\end{aligned}
$$
where $e\in W$ is the identity element.
\end{dfn}
In particular, for any $x\in W, s\in S$, \begin{equation}\label{eq-lusztig-right}
T_xT_s=\begin{cases} T_{xs} &\text{if $xs>x$,}\\
T_{xs}+\xi_sT_x &\text{if $xs<x$,}
\end{cases}
\end{equation}
where $\xi_s:=v^{L(s)}-v^{-L(s)}$ for any $s\in S$. For any $x,y\in W$, we have \begin{equation}\label{fxyz}
T_xT_y=\sum_{z\in W}f_{x,y,z}T_z,
\end{equation}
where $f_{x,y,z}\in\A$ for any triple $(x,y,z)$. It is clear that $f_{x,y,z}\in\N[\xi_s\mid s\in S]$ for any $x,y,z\in W$. A subset $I\subseteq S$ is called spherical if the subgroup $W_I$ of $W$ generated by $I$ is a finite parabolic subgroup of $W$. For any spherical subset $I$ of $S$, we use $w_{0,I}$ to denote the unique longest element in the finite parabolic subgroup $W_I$. We define $W^I:=\{d\in W\mid\ell(ds)>\ell(d),\forall\,s\in I\}$.

\begin{dfn} We define $$
N_L(W):=\max\bigl\{L(w_{0,I})\mid \text{$I\subseteq S$, $I$ is spherical}\bigr\}.
$$
\end{dfn}
Since $S$ is finite, $N_L(W)$ is finite. We say that $N\in\N$ is a bound for $(W,S,L)$ if $v^{-N}f_{x,y,z}\in\Z[v^{-1}]$ for any $x,y,z\in W$.

\begin{conj}\text{\rm (\cite[Conjecture 13.4]{L03})}\label{Lconj} $N_L(W)$ is a bound for any positively weighted Coxeter group $(W,S,L)$ of finite rank.
\end{conj}
Note that if Conjecture \ref{Lconj} holds, then $N_L(W)$ must be the optimal bound for any positively weighted Coxeter group $(W,S,L)$ of finite rank. This is because for any spherical subset $I\subseteq S$, $f_{w_{0,I},w_{0,I},w_{0,I}}=v^{L(w_{0,I})}+\text{some terms with lower degrees}$ by (\ref{eq-lusztig-leading}).

In \cite[Problem (b)]{L20}, Lusztig also conjectured the existence of a bound for $(W,S,L)$ but did not specify the explicit bound. Lusztig \cite{L85} introduced the notion of the $a$-function for Coxeter groups. Lusztig \cite[Lemma~13.5 and \S13.6]{L03} showed that $N$ is a bound for the positively weighted Coxeter group $(W,S,L)$ only if $N$ is a bound for the $a$-function of $(W,S,L)$. For any spherical subset $I$ of $S$, we have
\[
 a_W(w_{0,I})\ge a_{W_I}(w_{0,I})=L(w_{0,I}).
\]
The inequality follows from compatibility of the Kazhdan--Lusztig bases
under parabolic restriction \cite[Lemma~9.10(d)]{L03}, and the equality
from \cite[Proposition~13.8(a)]{L03} applied to the finite group $W_I$.
It follows that if Conjecture \ref{Lconj} holds then $N_L(W)$ must also be the optimal bound for the $a$-function of $(W,S,L)$.

The study of the boundedness of weighted Coxeter groups has attracted a lot of attention in the literature. Lusztig proved in \cite{L85} the conjecture for affine Weyl groups in the case $L=\ell$, and he pointed out (\cite{L03}) that the same proof remains valid in the weighted affine case; Xi proved in \cite{X12} the conjecture in the case $L=\ell$ for $(W,S)$ with complete Coxeter graph; Shi and Yang proved the conjecture for weighted universal Coxeter groups in \cite{SY1} and for weighted Coxeter groups with complete graph in \cite{SY2}. Li and Shi proved in \cite{LS} the conjecture for weighted Coxeter groups in which the order of $st$ is not $3$ for any $s,t\in S$. Some other special cases were studied in \cite{G}, \cite{GX}, \cite{L87}, \cite{xie17}, \cite{xie21} and \cite{Zhou}. Recently, a breakthrough was made by Chen and Hu in \cite{CH}, who solved \cite[Problem (b)]{L20}.

\begin{thm}\text{\rm (\cite{CH})}\label{CH} For any positively weighted Coxeter group $(W,S,L)$ of finite rank, there exists a constant $N'_L(W)$ such that $N'_L(W)$ is a bound for $(W,S,L)$.
\end{thm}

As pointed out by Chen and Hu in \cite[Example 5.3]{CH}, their bound $N'_L(W)$ does not always agree with $N_L(W)$ in Conjecture \ref{Lconj}. It is not clear how to deduce the original Conjecture \ref{Lconj} from the main result of Chen and Hu (Theorem \ref{CH}). In this paper we shall give a self-contained proof of Conjecture \ref{Lconj} without using Chen-Hu's main result Theorem \ref{CH}. The main result of this paper is the following theorem.
For $H\in\mathcal H$ we use $\deg H$ for the largest degree of a
standard basis coefficient of $H$, as in (\ref{dgh}).

\begin{thm}\label{mainthm} The maximum $$
N_L(W)_0:=\max\bigl\{\deg f_{x,y,z}\mid x,y,z\in W\bigr\}
$$
exists and is equal to $N_L(W)$. In particular, Conjecture \ref{Lconj} holds.
\end{thm}

Our approach to the proof of Theorem \ref{mainthm} is direct. The key observation in our approach is to focus on an integer $D_z$ and an element $p_z$ associated to $z\in W$, whose definitions are given as follows.

\begin{dfn}\label{def-dz} For any $z\in W$, we define \begin{equation}\label{dz}
D_z:=\max\bigl\{\deg(T_zT_x)\bigm| x\in W\bigr\}. \end{equation}
\end{dfn}
Applying \cite[Lemma~10.4(a),(c)]{L03}, we have
\begin{equation}\label{Degless}\deg(T_xT_y)\leq\min\{L(x),L(y)\}.
\end{equation} So the $D_z$ given in (\ref{dz}) is a well-defined finite integer.

Write $\mathcal R(x)=\{s\in S\mid\ell(xs)<\ell(x)\}$.
In the right weak order, $x\preceq_R y$ means that
$y=x\cdot u$ for some $u\in W$, where the dot denotes length additivity.

\begin{dfn}\label{pzI} For each $z\in W$, we fix a minimal element $p_z$ with respect to the right weak Bruhat order ``$\preceq_R$'' in the following subset $$
\bigl\{x\in W\mid {\deg}(T_zT_x)={D_z}\bigr\}. $$
Set $I:=\mathcal{R}(p_z)$.
\end{dfn}

For any $p\in W$, the longest element of $W_{\mathcal R(p)}$ gives
the lower bound $D_p\ge L(w_{0,\mathcal R(p)})$ (see Lemmas \ref{prp-lusztig-coefficients}, \ref{prp-descent-spherical}).
Proposition~\ref{lem-lusztig-extensions} characterizes the elements $p$
for which equality holds and determines $\deg(T_pT_x)$ for every
$x\in W$ in that case. The element $p_z$ chosen in
Definition~\ref{pzI} satisfies this criterion. In particular, for
$I=\mathcal R(p_z)$ and $x\in W$, we have $p_zx=p_z\cdot x$ if and only if
$x^{-1}\in W^I$. We obtain the following theorem.

\begin{thm}\label{thm-lusztig-minimal}
Let $z\in W$. Let $p_z$ and $I$ be given as in Definition \ref{pzI}. Then for every $w\in W_I$ and $d\in W^I$,
\[
{\deg}(T_{p_z}T_{wd^{-1}})=L(w).
\]
Moreover, ${D_z}\le D_{p_z}=L(w_{0,I})$.
\end{thm}
The proofs of both Theorem \ref{thm-lusztig-minimal} and Theorem \ref{mainthm} are given in Section 4. Note that for any $y\in W$, there is a unique coset decomposition $y=w\cdot d^{-1}$ with $d\in W^I$ and $w\in W_I$. Thus Theorem~\ref{thm-lusztig-minimal} completely determines ${\deg}(T_{p_z}T_y)$ via $L(w)$ for every $y\in W$, which is also quite interesting in its own right.

We organize this paper as follows. In Section 2, we fix notation and recall some preliminary results on Iwahori-Hecke algebras. We establish several elementary properties of the structure constants $f_{x,y,z}$ and the integers $D_z$. We also show that the left and right descent sets of every
element of $W$ are spherical. In Section 3, we prove two inequalities for the degrees of structure constants and products of standard basis elements (Propositions \ref{prp-lusztig-parabolic} and \ref{prp-lusztig-comparison}). In Section 4, we characterize the elements $p\in W$ satisfying $D_p = L(w_{0,\mathcal{R}(p)})$ in Proposition \ref{lem-lusztig-extensions}. We then apply this characterization to $p_z$ to prove Theorem \ref{thm-lusztig-minimal}, from which Theorem \ref{mainthm} follows.
\medskip

After completing the first version of this paper, we learned of the preprint ``Sharp bound for Lusztig's $a$-function on Coxeter groups" by K.~Gan, Q.~Tang and X.~Xie, who claimed they also prove Conjecture \ref{Lconj}. Their proof draws on two key ideas from Q.~Tang's AI-generated preprint ``Lusztig's sharp bound for Hecke algebras" (2026), \url{https://hexagonmath.org/2611.00210v2}. We use a different approach in this paper.

\medskip
\bigskip

\medskip
\section{Preliminaries}

Let $(W,S)$ be a Coxeter group of finite rank. Let $\ell(-)$ be the length function on $W$. If $x,y\in W$ satisfy that $\ell(xy)=\ell(x)+\ell(y)$ then we write $xy=x\cdot y$. Let $L: W\rightarrow\N$ be a positive weight function, i.e., $L(s)>0$ for any $s\in S$ and $L(xy)=L(x)+L(y)$ for any $x,y\in W$ such that $\ell(xy)=\ell(x)+\ell(y)$.

Let $\mathcal{H}$ be the Iwahori-Hecke algebra associated to $(W,S,L)$ introduced in Definition \ref{hecke}. Let $\tau: \mathcal{H}\rightarrow\A$ be the $\A$-linear map which is uniquely determined by $\tau(T_w):=\delta_{w,e}$ for any $w\in W$. Let $\ast$ be the unique anti-involution of $\mathcal{H}$ which is defined on the standard basis by
$T_w^{*}:=T_{w^{-1}}$ for any $w\in W$.

\begin{lem}\label{trace}\text{\rm (\cite[Lemma 10.4]{L03})} The $\A$-linear map $\tau$ is a symmetric form on $\mathcal{H}$. That is to say, for any $h,h'\in\mathcal{H}$, we have $\tau(hh')=\tau(h'h)$. Moreover, $\tau(h^*)=\tau(h)$ for any $h\in\mathcal{H}$, and $\tau(T_{x^{-1}}T_y)=\delta_{x,y}$ for any $x,y\in W$.
\end{lem}

\begin{proof} For any $w\in W$, we have $\tau(T_w)=\delta_{w,e}=\delta_{w^{-1},e}=\tau(T_{w^{-1}})=\tau(T_w^{*})$. This implies $\tau(h^*)=\tau(h)$ for any $h\in\mathcal{H}$. The other statements of the lemma follow from \cite[Lemma 10.4]{L03}.\end{proof}

\begin{dfn} For $x\in W, H\in\mathcal{H}$ and $f\in\mathcal{A}$, let $[T_x]H$ denote the coefficient of $T_x$ in the expansion of $H$ in the standard basis of $\mathcal H$. For $n\in\Z$, let $[v^n]f$ denote the coefficient of the monomial $v^n$ in the Laurent polynomial $f$.
\end{dfn}
For $0\ne f\in\A$, let $\deg f$ be the largest integer $n$ such that
$[v^n]f\ne0$, and put $\deg 0=-\infty$. For any $H\in\mathcal{H}$, we define \begin{equation}\label{dgh}
\deg H:=\max\bigl\{\deg([T_x]H)\mid x\in W\bigr\}.
\end{equation}

\begin{lem}\label{xyz} Let $x,y,z\in W$. We have $f_{z,x,y}=f_{x,y^{-1},z^{-1}}=f_{z^{-1},y,x}$ and $D_z=D_{z^{-1}}$.
\end{lem}
\begin{proof} Applying Lemma \ref{trace}, we see $\tau(T_{y^{-1}}(T_zT_x))=\tau(T_{x^{-1}}(T_{z^{-1}}T_y))$. It follows that $f_{z,x,y}=f_{z^{-1},y,x}$.

Applying the anti-involution $*$, we see $[T_y](T_zT_x)=[T_{y^{-1}}](T_{x^{-1}}T_{z^{-1}})$. Since $$
f_{z,x,y}=[T_y](T_zT_x),\quad f_{x,y^{-1},z^{-1}}=f_{x^{-1},z^{-1},y^{-1}}=[T_{y^{-1}}](T_{x^{-1}}T_{z^{-1}}),
$$
it follows that $f_{x,y^{-1},z^{-1}}=f_{z,x,y}=f_{z^{-1},y,x}$. As a result, we deduce $D_z=D_{z^{-1}}$.
\end{proof}

Let ``$\leq$'' be the Bruhat order (\cite[\S5.9]{Humphreys}) on $W$. Recall that for any $w\in W$, the left descent set $\mathcal{L}(w)$ and the right descent set $\mathcal{R}(w)$ of $w$ are defined respectively as follows: $$
\mathcal{L}(w):=\{s\in S\mid sw<w\},\quad \mathcal{R}(w):=\{s\in S\mid ws<w\}.
$$

\begin{prop}[{\cite[\S1.2]{CH}}]\label{prp-chen-hu}
Let $x,y\in W$. Let $s_1\cdots s_n$ be a reduced expression of $y$, where $s_i\in S, \forall\,1\leq i\leq n$. For any subset $K\subseteq\{1,\ldots,n\}$, put $\xi_K=\prod_{i\in K}\xi_{s_i}$, with $\xi_\varnothing=1$. We put $x_{K,0}:=x$. For each $1\le i\le n$, let $x_{K,i}$ be the product obtained from $xs_1\cdots s_i$ by omitting the factors $s_j$ with $j\in K\cap\{1,2,\cdots,i\}$. Then \begin{equation}\label{eq-lusztig-expansion-right}
T_xT_y=\sum_{K}\xi_K T_{x_{K,n}},
\end{equation}
where the sum is over all $K\subseteq\{1,2,\cdots,n\}$ such that
$s_{i}\in\mathcal{R}(x_{K,i-1})$ whenever $i\in K$.
\end{prop}

\begin{proof}
Expand $T_xT_{s_1}\cdots T_{s_n}$ by successive applications of
(\ref{eq-lusztig-right}). At step $i$ choose
$\xi_{s_i}T_{x_{K,i-1}}$ if $i\in K$ and
$T_{x_{K,i-1}s_i}$ if $i\notin K$. The first choice is available
precisely when $s_i\in\mathcal R(x_{K,i-1})$, and the second is
always available. Each admissible $K$ contributes the summand
$\xi_K T_{x_{K,n}}$. Summing over these $K$ gives
(\ref{eq-lusztig-expansion-right}).
\end{proof}

\begin{cor} Let $x,y\in W$. Let $s_n\cdots s_1$ be a reduced expression of $x$, where $s_i\in S, \forall\,1\leq i\leq n$. For any subset $K\subseteq\{1,\ldots,n\}$, we put $y_{K,0}:=y$.
For each $K$ and $1\le i\le n$, let $y_{K,i}$ be the product obtained from $s_i\cdots s_1y$ by omitting
the factors $s_j$ with $j\in K\cap\{1,2,\cdots,i\}$. Then \begin{equation}\label{eq-lusztig-expansion-left}
T_xT_y=\sum_K\xi_K T_{y_{K,n}},
\end{equation}
where the sum is over all $K\subseteq\{1,2,\cdots,n\}$ such that $s_i\in\mathcal{L}(y_{K,i-1})$ whenever $i\in K$.
\end{cor}

\begin{proof}
Apply Proposition~\ref{prp-chen-hu} to $T_{y^{-1}}T_{x^{-1}}$
and then apply the anti-involution $*$.
\end{proof}

Each $\xi_K$ is monic of degree $\sum_{i\in K}L(s_i)$.
Thus every nonzero $f_{x,y,z}$ has positive leading coefficient.

\begin{lem}\label{ladd} For any $x,y\in W$, we have $L(xy)\leq L(x)+L(y)$.
\end{lem}
\begin{proof} This follows by induction on $\ell(y)$.
\end{proof}

\begin{lem}\label{prp-lusztig-coefficients}
For all $x,y,z\in W$, we have $f_{x,y,xy}=1$ and \begin{equation}\label{eq-lusztig-term}
\deg f_{x,y,z}+L(zy^{-1})\le L(x).
\end{equation}
Moreover, \begin{equation}\label{eq-lusztig-leading}
[v^{L(x)}]f_{x,y,z}=
\begin{cases}
1 &\text{if }y=z\text{ and }x\in W_{\mathcal{L}(y)},\\
0 &\text{otherwise}.
\end{cases}
\end{equation}
\end{lem}

\begin{proof} Fix a reduced expression $s_n\cdots s_1$ of $x$. For each subset $K\subseteq\{1,2,\cdots,n\}$ in
(\ref{eq-lusztig-expansion-left}), we set $\{i_1<\cdots<i_k\}:=\{1,\ldots,n\}\setminus K$. If $y_{K,n}=z$, then
\[
zy^{-1}=s_{i_k}\cdots s_{i_1},\qquad \ell(zy^{-1})\le k=n-|K|.
\]
For $z=xy$, this gives $n=\ell(x)=\ell(zy^{-1})\le n-|K|$, so only
$K=\varnothing$ contributes to $T_{xy}$. Thus $f_{x,y,xy}=1$.

By the Deletion Condition, the expression $s_{i_k}\cdots s_{i_1}$ for
$zy^{-1}$ can be reduced by deleting pairs of letters. Since
$L(s)>0$ for all $s\in S$, by Lemma \ref{ladd} we have
\[
L(zy^{-1})\le\sum_{i\notin K}L(s_i).
\]
Hence
\[
\deg\xi_K
=\sum_{i\in K}L(s_i)
=L(x)-\sum_{i\notin K}L(s_i)
\le L(x)-L(zy^{-1}).
\]
Summing over all such $K$ gives (\ref{eq-lusztig-term}).

The last paragraph also implies that only $\xi_{\{1,\ldots,n\}}$ can contribute to the coefficient of $v^{L(x)}$ in $f_{x,y,z}$. In this case $y_{K,0}=\cdots=y_{K,n}=y$, and the condition in
(\ref{eq-lusztig-expansion-left}) becomes
\[
s_i\in\mathcal{L}(y),\quad\,\forall\,1\le i\le n,
\quad\Longleftrightarrow\quad x\in W_{\mathcal{L}(y)},
\]
since every reduced expression for an element of a standard parabolic
subgroup uses only its simple generators \cite[Theorem~5.5(b)]{Humphreys}. Since $\xi_{\{1,\ldots,n\}}$ is monic, (\ref{eq-lusztig-leading}) follows.
\end{proof}

\begin{lem}\label{xu} Let $x,y,z,u\in W$. If $xu=x\cdot u$, then $\deg f_{z,x,y}\leq\deg f_{z,xu,yu}$. Moreover, \begin{equation}\label{eq-lusztig-zero}
\deg(T_xT_y)=0\quad\Longleftrightarrow\quad xy=x\cdot y.
\end{equation}
\end{lem}

\begin{proof} By assumption, $xu=x\cdot u$. Thus $T_zT_{xu}=(T_zT_x)T_u$. By Lemma \ref{prp-lusztig-coefficients}, $f_{y,u,yu}=1$. Since $$
f_{z,x,y}=[T_y](T_zT_x),\quad (T_zT_x)T_u=T_z(T_xT_u)=T_zT_{xu}, \quad f_{z,xu,yu}=[T_{yu}](T_zT_{xu}),
$$
the contribution of $f_{z,x,y}T_y$ to $[T_{yu}]((T_zT_x)T_u)$ is
$f_{z,x,y}f_{y,u,yu}=f_{z,x,y}$. By positivity of the leading
coefficients of the nonzero summands, it follows that $\deg f_{z,x,y}\leq\deg f_{z,xu,yu}$. This proves the first part of the lemma.

For the second part of the lemma, one direction is clear. That is, if $xy=x\cdot y$, then it is clear that $\deg(T_xT_y)=\deg T_{xy}=0$. Conversely, suppose $\deg(T_xT_y)=0$ and $xy\neq x\cdot y$. In this case we fix a reduced expression $s_n\cdots s_1$ of $x$ and put
\[
k:=\min\{i\in\{1,\ldots,n\}\mid s_i\in\mathcal{L}(s_{i-1}\cdots s_1y)\},
\]
where $s_{i-1}\cdots s_1:=e$ for $i=1$. The assumption $xy\neq x\cdot y$ ensures the existence of $k$. The minimality of $k$ implies that $\ell(s_{k-1}\cdots s_1y)=k-1+\ell(y)$.
In (\ref{eq-lusztig-expansion-left}), $K:=\{k\}$ gives the summand \[
\xi_{s_k}T_{s_n\cdots\widehat{s_k}\cdots s_1y},
\]
where the hat denotes omission. Hence ${\deg}(T_xT_y)\ge L(s_k)>0$. This proves the second part of the lemma and hence completes the proof of the whole lemma.
\end{proof}

In order to prove Theorem \ref{mainthm}, it suffices to show that for any $z\in W$, there is a spherical subset $I$ of $S$ such that $D_z\leq L(w_{0,I})\leq N_L(W)$. Recall that the right
weak Bruhat order ``$\preceq_R$'' (\cite[Definition 3.1.1]{BB}) on $W$ is defined by \begin{equation}\label{weakOrder}
x\preceq_R y\quad\Longleftrightarrow\quad y=x\cdot u\text{ for some }u\in W.
\end{equation}
We define $x\preceq_L y$ if and only if $x^{-1}\preceq_R y^{-1}$.

\begin{lem}\label{prp-descent-spherical}
For every $w\in W$, both $\mathcal{L}(w)$ and $\mathcal{R}(w)$ are spherical subsets of $S$. Moreover, if $I\subseteq\mathcal{R}(w)$, then $I$ is spherical and the parabolic decomposition of $w$ with respect to $W_I$ is
\[
w=d\cdot w_{0,I},\qquad d=ww_{0,I}\in W^I.
\]
\end{lem}

\begin{proof} Let $I\subseteq\mathcal{R}(w)$, and write the unique coset decomposition $w=d\cdot u$ with $d\in W^I$ and $u\in W_I$. For any $s\in I$, we have $ws=d\cdot(us)$ since $d\in W^I$ and $us\in W_I$, so
\[
\ell(us)=\ell(ws)-\ell(d)<\ell(w)-\ell(d)=\ell(u).
\]
Thus, in the Coxeter system $(W_I,I)$, the left descent set of $u^{-1}$ is $I$. By \cite[Proposition~2.3.1(ii)]{BB}, $W_I$ is finite and $u^{-1}=w_{0,I}$, whence $u=w_{0,I}$ and $w=d\cdot w_{0,I}$. Taking $I=\mathcal{R}(w)$ shows that $\mathcal{R}(w)$ is spherical, and applying this to $w^{-1}$ shows that $\mathcal{L}(w)=\mathcal{R}(w^{-1})$ is spherical as well.
\end{proof}

\medskip
\section{\texorpdfstring{Some inequalities on $D_z$ and the degrees of structure constants $f_{x,y,z}$}{Some inequalities on D(z) and the degrees of structure constants f(x,y,z)}}\label{sec-lusztig-estimates}

In this section we prove two inequalities involving $f_{x,y,z}, D_z, \deg(T_xT_y)$ (Propositions \ref{prp-lusztig-parabolic} and \ref{prp-lusztig-comparison}). These inequalities play an important role in the proofs of our main results in Section~\ref{sec-lusztig-proof}.

\begin{prop}\label{prp-lusztig-parabolic}
Let $J\subseteq S$ be spherical. Let $d_1,d_2\in W^J$ and
$w_1,w_2\in W_J$. For every $z\in W$, \begin{equation}\label{eq-lusztig-parabolic}
\deg f_{z,d_1w_1,d_2w_2}+L(w_2w_1^{-1})
\le\deg f_{z,d_1w_{0,J},d_2w_{0,J}}.
\end{equation}
Moreover, \begin{equation}\label{eq-lusztig-parabolic-top}
[v^{D_z}]f_{z,d_1w_1,d_2w_2}
=\delta_{w_1,w_2}\sum_{x\in W_{\mathcal{L}(w_1)}}
[v^{D_z-L(x)}]f_{z,d_1,d_2x}.
\end{equation}
\end{prop}
\begin{proof}
Since $d_1\in W^J$, we have
\[
T_zT_{d_1w_1}=(T_zT_{d_1})T_{w_1}
=\sum_{d\in W^J}\sum_{x\in W_J}f_{z,d_1,dx}T_dT_xT_{w_1}.
\]
For $d\in W^J$ and $x,w_1\in W_J$,
\[
T_dT_xT_{w_1}=\sum_{y\in W_J}f_{x,w_1,y}T_{dy}.
\]
If $dy=d_2w_2$, uniqueness of the left $W_J$-coset decomposition gives
$d=d_2$ and $y=w_2$. Hence by taking the coefficient of
$T_{d_2w_2}$ in $T_zT_{d_1w_1}$, we obtain \begin{equation}\label{eq-lusztig-coset}
f_{z,d_1w_1,d_2w_2}=\sum_{x\in W_J}f_{z,d_1,d_2x}f_{x,w_1,w_2}.
\end{equation}

For $x\in W_J$, Lemma~\ref{prp-lusztig-coefficients} gives
\[
\deg f_{x,w_1,w_2}+L(w_2w_1^{-1})\le L(x),\qquad
\deg f_{x,w_{0,J},w_{0,J}}=L(x),
\]
where the second equality follows from $\mathcal{L}(w_{0,J})=J$ and $x^{-1}\preceq_R w_{0,J}$.
Taking $w_1=w_2=w_{0,J}$ in (\ref{eq-lusztig-coset}) and using positivity of the leading coefficients, we obtain \begin{equation}\label{eq-lusztig-parabolic-max}
\deg f_{z,d_1w_{0,J},d_2w_{0,J}}
=\max_{x\in W_J}\{\deg f_{z,d_1,d_2x}+L(x)\}.
\end{equation}
For arbitrary $w_1,w_2\in W_J$, we therefore have
\[
\begin{aligned}
\deg f_{z,d_1w_1,d_2w_2}+L(w_2w_1^{-1})
&\le\max_{x\in W_J}\{\deg f_{z,d_1,d_2x}+L(x)\}\\
&=\deg f_{z,d_1w_{0,J},d_2w_{0,J}}.
\end{aligned}
\]

By (\ref{eq-lusztig-parabolic-max}) and Lemma~\ref{prp-lusztig-coefficients}, for every $x\in W_J$ we have
\[
\deg f_{z,d_1,d_2x}\le D_z-L(x),\qquad \deg f_{x,w_1,w_2}\le L(x).
\]
Taking the coefficient of $v^{D_z}$ on both sides of (\ref{eq-lusztig-coset}) gives
\[
[v^{D_z}]f_{z,d_1w_1,d_2w_2}
=\sum_{x\in W_J}\bigl([v^{D_z-L(x)}]f_{z,d_1,d_2x}\bigr)\bigl([v^{L(x)}]f_{x,w_1,w_2}\bigr),
\]
and substituting (\ref{eq-lusztig-leading}) yields (\ref{eq-lusztig-parabolic-top}).
This completes the proof of the proposition.
\end{proof}

Let $z\in W$. Suppose $\deg f_{z,x,y}={D_z}$, where $x,y\in W$. For any spherical subset $J$ of $S$, write
$x=d_1\cdot w_1$ and $y=d_2\cdot w_2$ with $d_1,d_2\in W^J$ and
$w_1,w_2\in W_J$. Then (\ref{eq-lusztig-parabolic}) gives
\[
{D_z}+L(w_2w_1^{-1})\le\deg f_{z,d_1w_{0,J},d_2w_{0,J}}\le {D_z}.
\]
Thus $L(w_2w_1^{-1})=0$ and hence $w_1=w_2$. In particular, for
$J=\{s\}$,
\[
s\in\mathcal{R}(x)\quad\Longleftrightarrow\quad w_1=s
\quad\Longleftrightarrow\quad w_2=s
\quad\Longleftrightarrow\quad s\in\mathcal{R}(y).
\]
Since $s\in S$ is arbitrary, we obtain
\begin{equation}\label{eq-lusztig-same-descents}
\deg f_{z,x,y}={D_z}\quad\Longrightarrow\quad
\mathcal{R}(x)=\mathcal{R}(y).
\end{equation}

\begin{prop}\label{prp-lusztig-comparison}
Let $x,y,z\in W$ with $f_{z,x,y}\ne0$. For every $z'\in W$,
\begin{equation}\label{eq-lusztig-compare}
\bigl|{\deg}(T_xT_{z'})-{\deg}(T_yT_{z'})\bigr|
\le {D_z}-\deg f_{z,x,y}.
\end{equation}
\end{prop}

\begin{proof}
Expanding the two sides of $(T_zT_x)T_{z'}=T_z(T_xT_{z'})$, we obtain\[
(T_zT_x)T_{z'}=\sum_{y'\in W}f_{z,x,y'}T_{y'}T_{z'},\quad\,
T_z(T_xT_{z'})=\sum_{x'\in W}f_{x,z',x'}T_zT_{x'}.
\]
In the first sum, consider the term with $y'=y$. In the second sum,
use ${\deg}(T_zT_{x'})\le {D_z}$ for every $x'\in W$. By
positivity of the leading coefficients, \[
\begin{aligned}
\deg f_{z,x,y}+{\deg}(T_yT_{z'})
&\le{\deg}\bigl((T_zT_x)T_{z'}\bigr)={\deg}\bigl(T_z(T_xT_{z'})\bigr)\\
&\le {D_z}+\max_{x'\in W}\deg f_{x,z',x'}={D_z}+{\deg}(T_xT_{z'}).
\end{aligned}
\]
Replacing $(z,x,y)$ by $(z^{-1},y,x)$ and using Lemma \ref{xyz}, we obtain
\[
{\deg}(T_xT_{z'})-{\deg}(T_yT_{z'})
\le D_{z^{-1}}-\deg f_{z^{-1},y,x}={D_z}-\deg f_{z,x,y}.
\]
This proves (\ref{eq-lusztig-compare}) and hence completes the proof of Proposition \ref{prp-lusztig-comparison}.
\end{proof}

\medskip
\section{Proof of Theorem \ref{thm-lusztig-minimal} and Theorem \ref{mainthm}}\label{sec-lusztig-proof}

In this section, we prove Theorems~\ref{thm-lusztig-minimal} and~\ref{mainthm}. We first establish the equivalence of the
three conditions in Proposition~\ref{lem-lusztig-extensions}. Equation~(\ref{eq-lusztig-adjacent}) below shows that $p_z$
satisfies condition (ii), which yields Theorem~\ref{thm-lusztig-minimal}. We then deduce Theorem~\ref{mainthm} from Theorem~\ref{thm-lusztig-minimal}.

Fix $z\in W$ and let $p_z$ and $I=\mathcal R(p_z)$ be as in
Definition~\ref{pzI}. Choose $y\in W$ with $\deg f_{z,p_z,y}=D_z$.
By (\ref{eq-lusztig-same-descents}), $\mathcal R(y)=I$.
For $t\in I$, comparing the coefficients of $T_y$ in
$T_zT_{p_z}=(T_zT_{p_zt})T_t$ gives
\[
 f_{z,p_z,y}=f_{z,p_zt,yt}+\xi_t f_{z,p_zt,y}.
\]
Since $p_zt\prec_R p_z$, the minimality of $p_z$ gives
$\deg f_{z,p_zt,yt}\le\deg(T_zT_{p_zt})<D_z$. Hence
\begin{equation}\label{eq-lusztig-adjacent}
 \deg f_{z,p_zt,y}=D_z-L(t)\qquad(t\in I).
\end{equation}

\begin{prop}\label{lem-lusztig-extensions}
Let $p\in W$ and put $I=\mathcal R(p)$. The following conditions are equivalent.
\begin{enumerate}
\item[\rm (i)] $D_p=L(w_{0,I})$.
\item[\rm (ii)] For each $t\in I$ there exist $z,y\in W$, possibly depending
on $t$, such that
\[
 \deg f_{z,p,y}=D_z,\qquad \deg f_{z,pt,y}=D_z-L(t).
\]
\item[\rm (iii)] For every $w\in W_I$ and $d\in W^I$,
\[
 \deg(T_pT_{wd^{-1}})=L(w).
\]
\end{enumerate}
In particular, for every $z\in W$, the element $p_z$ of
Definition~\ref{pzI} satisfies these conditions. Hence, with $I=\mathcal R(p_z)$,
for every $x\in W$ we have
\[
 p_zx=p_z\cdot x\quad\iff\quad x^{-1}\in W^I.
\]
\end{prop}

\begin{proof}
$\mathrm{(i)}\Rightarrow\mathrm{(ii)}$.
By Lemma~\ref{prp-descent-spherical}, write $p=d_0\cdot w_{0,I}$
with $d_0\in W^I$. For any $w\in W_I$, by Lemma~\ref{xyz} and by taking
the coefficient of $T_p$ in $T_{d_0w}T_{w_{0,I}}=T_{d_0}(T_wT_{w_{0,I}})$,
we have
\begin{equation}\label{3formulaes}
 f_{p^{-1},d_0w,w_{0,I}}=f_{d_0w,w_{0,I},p}
 =f_{w,w_{0,I},w_{0,I}}.
\end{equation}
By Lemma~\ref{prp-lusztig-coefficients}, $\deg f_{w,w_{0,I},w_{0,I}}=L(w)$.
In particular, taking $w=w_{0,I}$ gives
\[
 D_p=D_{p^{-1}}\ge\deg f_{p^{-1},p,w_{0,I}}
 =\deg f_{w_{0,I},w_{0,I},w_{0,I}}=L(w_{0,I})
\]
for every $p\in W$. Under \textup{(i)} equality $L(w_{0,I})=D_p$ holds.
So the above equality implies
\[
 \deg f_{p^{-1},p,w_{0,I}}=D_p.
\]
For each $t\in I$, taking $w=w_{0,I}t$ in (\ref{3formulaes}) and using
$w_{0,I}=(w_{0,I}t)\cdot t$, we have
\[
 \deg f_{p^{-1},pt,w_{0,I}}=L(w_{0,I}t)=L(w_{0,I})-L(t)=D_p-L(t).
\]
Thus \textup{(ii)} holds for each $t\in I$ with
$z=p^{-1}=(d_0w_{0,I})^{-1}$ and $y=w_{0,I}$.

$\mathrm{(ii)}\Rightarrow\mathrm{(iii)}$.
We first prove that for every $x\in W$,
\begin{equation}\label{eq-lusztig-length-additivity}
 px=p\cdot x\quad\iff\quad x^{-1}\in W^I.
\end{equation}
The forward implication is immediate since $px=p\cdot x$ implies
\[
 I\cap\mathcal{R}(x^{-1})=\mathcal{R}(p)\cap\mathcal{R}(x^{-1})
 =\mathcal{R}(p)\cap\mathcal{L}(x)=\varnothing.
\]
Indeed, if $s\in\mathcal{R}(p)\cap\mathcal{L}(x)$, then
$px=(ps\cdot s)\cdot(s\cdot sx)$, a contradiction.

For the converse, suppose that there exists $x\in W$ such that $x^{-1}\in W^I$ but $px\neq p\cdot x$. Choose such an $x$ of least length $n$ and fix a reduced expression $x=s_1\cdots s_n$. Since
$s_1 \in \mathcal{L}(x) = \mathcal{R}(x^{-1})$, we have
$s_1\notin I = \mathcal{R}(p)$. Thus our assumption $px\neq p\cdot x$ implies $n\ge2$. Whenever
$x=x_1\cdot x_2$ with $\ell(x_1)<n$, we have
$\mathcal{L}(x_1)\subseteq\mathcal{L}(x)$, so $x_1^{-1}\in W^I$ and
$px_1=p\cdot x_1$ by the minimality of $\ell(x)$.

Taking $x_1:=xs_n$ gives $pxs_n=p\cdot(xs_n)$. Then
$\ell(pxs_n)=\ell(p) + n - 1$. Now $\ell(px)<\ell(p)+n$ gives
$\ell(px)=\ell(pxs_n)-1$. Thus $J:=\mathcal{R}(pxs_n)$ contains both
$s_{n-1},s_n$ and is spherical by
Lemma~\ref{prp-descent-spherical}. Write
\[
x=d\cdot w,\qquad pd=d_1\cdot w_1,\qquad
d,d_1\in W^J,\quad w,w_1\in W_J.
\]
Since $xs_ns_{n-1}\in xW_J$, we have $\ell(d)\le n-2$. Taking
$x_1=d$ gives $d^{-1}\in W^I$ and $pd=p\cdot d$ by the minimality of $\ell(x)$.

Take $s\in\mathcal{R}(w_1)$. Since $s\in J$ and $d,d_1\in W^J$, we
have $ds=d\cdot s$ but $$\ell(pds)=\ell(d_1\cdot(w_1s))=\ell(pd)-1.$$ As $\ell(ds)\leq n-2+1<n$,
minimality gives $(ds)^{-1}\notin W^I$ because otherwise we would have $$
\ell(pds)=\ell(p)+\ell(ds)=\ell(p)+\ell(d)+1=\ell(pd)+1,
$$
which is a contradiction. Now choose
$t\in I\cap\mathcal{L}(ds)$. Note that $\ell(td)>\ell(d)$ because $d^{-1}\in W^I$. We have $\ell(td)=\ell(d)+1=\ell(ds)$ and $\ell(tds)=\ell(d)$. Applying \cite[Proposition 1.10]{L03}, we deduce $ds=td$ and hence
$L(s)=L(t)$. Moreover, as $pt<p$, we have \begin{equation}\label{2facts} pds=pt\cdot d,\qquad s\notin\mathcal{L}(w).
\end{equation}
Indeed, $\ell(pds)=\ell(p)+\ell(d)-1=\ell(pt)+\ell(d)$, and
$s\in\mathcal{L}(w)$ would give $t\in\mathcal{L}(x)$ since
$tx=tdw=dsw$, which contradicts $x^{-1}\in W^I$.

For this $t$, choose $z,y$ as in \textup{(ii)}. Since $pd=p\cdot d$
and $pds=pt\cdot d$, Lemma~\ref{xu} gives
\[
\begin{aligned}
 \deg f_{z,pd,yd}&=D_z,\\
 \deg f_{z,pds,yd}&=\deg f_{z,ptd,yd}\ge\deg f_{z,pt,y}
 =D_z-L(t)=D_z-L(s).
\end{aligned}
\]
Write $yd=d_2\cdot w_2$ with $d_2\in W^J$ and $w_2\in W_J$.
Applying (\ref{eq-lusztig-parabolic}) to the first coefficient gives
$w_2=w_1$. Applying it to the second with $pds=d_1\cdot(w_1s)$ and using $s\in\mathcal{R}(w_1)$ gives
\[
{D_z}-L(s)+L(w_1sw_1^{-1})\le\deg f_{z,d_1w_{0,J},d_2w_{0,J}}\le {D_z}.
\]
Simplifying, we get $L(w_1sw_1^{-1})\le L(s)$. Consequently, using Lemma \ref{ladd}, we get
\[
L(w_1)\le L(w_1sw_1^{-1})+L(w_1s)\le L(s)+L(w_1s)=L(w_1).
\]
Equality in the first inequality implies
$w_1=(w_1sw_1^{-1})\cdot(w_1s)$, since deleting a pair of letters
strictly decreases the total weight. As $\ell(w_1s)=\ell(w_1)-1$, we
obtain $w_1sw_1^{-1}\in S$ and
\begin{equation}\label{notin}
w_1sw_1^{-1}\in\mathcal{L}(w_1)\setminus\mathcal{L}(w_1s)
\qquad \forall\,s\in\mathcal{R}(w_1).
\end{equation}

Put $K=\mathcal{L}(w_1)$. Applying Lemma~\ref{prp-descent-spherical} to $w_1^{-1}$ and taking inverses, we write $w_1=w_{0,K}\cdot w'$. If $w'\ne e$,
take $s\in\mathcal{R}(w')\subseteq\mathcal{R}(w_1)$. Then
$w_1s=w_{0,K}\cdot(w's)$, so $K\subseteq\mathcal{L}(w_1s)$, a
contradiction to (\ref{notin}). Hence $w_1=w_{0,K}$.

By the second assertion of (\ref{2facts}) and the last paragraph, we see that $\mathcal{R}(w_1)=K$ is disjoint from
$\mathcal{L}(w)$. Thus $w^{-1}\in W^K$ and $w_1w=w_1\cdot w$.
Since $d_1\in W^J$, we obtain $px=d_1\cdot w_1\cdot w=p\cdot x$, a
contradiction.

Now fix $t\in I$ and choose $z,y$ as in \textup{(ii)}.
Applying Proposition~\ref{prp-lusztig-comparison} to
$f_{z,p,y}$ and $f_{z,pt,y}$ gives, for every $u\in W$,
\[
\begin{aligned}
\bigl|\deg(T_pT_u)-\deg(T_yT_u)\bigr|
&\le D_z-\deg f_{z,p,y}=0,\\
\bigl|\deg(T_{pt}T_u)-\deg(T_yT_u)\bigr|
&\le D_z-\deg f_{z,pt,y}=L(t).
\end{aligned}
\]
Consequently, we obtain
\begin{equation}\label{inequa1}
 \deg(T_{pt}T_u)\le L(t)+\deg(T_yT_u)=L(t)+\deg(T_pT_u).
\end{equation}
If $tu=t\cdot u$, then $T_pT_{tu}=T_{pt}T_u+\xi_t T_pT_u$
since $t\in\mathcal{R}(p)$.
By positivity of the leading coefficients and (\ref{inequa1}),
\[
 \deg(T_pT_{tu})=L(t)+\deg(T_pT_u).
\]
For $w\in W_I$ and $d\in W^I$, we have $wd^{-1}=w\cdot d^{-1}$.
We have $pd^{-1}=p\cdot d^{-1}$ by (\ref{eq-lusztig-length-additivity}).
Iterating along a reduced expression for $w$, we obtain
\[
 \deg(T_pT_{wd^{-1}})=L(w)+\deg(T_pT_{d^{-1}})=L(w).
\]

$\mathrm{(iii)}\Rightarrow\mathrm{(i)}$.
Every element of $W$ has the form $wd^{-1}$ with $w\in W_I$ and
$d\in W^I$. Since $w_{0,I}=w\cdot(w^{-1}w_{0,I})$ for every $w\in W_I$,
we obtain $D_p=\max_{w\in W_I}L(w)=L(w_{0,I})$.

Finally, for each $z\in W$, equation (\ref{eq-lusztig-adjacent}) shows
that $p_z$ satisfies \textup{(ii)} with the $y$ chosen at the start of this section.
The last assertion follows from (\ref{eq-lusztig-length-additivity}).
\end{proof}

\noindent
\textbf{Proof of Theorem~\ref{thm-lusztig-minimal}:}
Let $z\in W$ and choose $y\in W$ with $\deg f_{z,p_z,y}=D_z$.
By (\ref{eq-lusztig-adjacent}), we have
$\deg f_{z,p_zt,y}=D_z-L(t)$ for every $t\in I$.
Thus the same pair $z,y$ verifies condition \textup{(ii)} of
Proposition~\ref{lem-lusztig-extensions} for $p=p_z$ and all $t\in I$.
By \textup{(iii)} and \textup{(i)} of that proposition,
\[
 \deg(T_{p_z}T_{wd^{-1}})=L(w)\quad(w\in W_I,\ d\in W^I),
 \qquad D_{p_z}=L(w_{0,I}).
\]
Finally, Lemma~\ref{xyz} gives
\[
 D_z=\deg f_{z,p_z,y}=\deg f_{p_z,y^{-1},z^{-1}}\le D_{p_z}.
\]
This completes the proof of Theorem~\ref{thm-lusztig-minimal}.\hfill\qed

\medskip
\noindent
\textbf{Proof of Theorem~\ref{mainthm}:} By Theorem~\ref{thm-lusztig-minimal}, ${D_z}\le D_{p_z}=L(w_{0,I})\leq N_L(W)$ for every
$z\in W$ with $I=\mathcal{R}(p_z)$. Thus $N_L(W)_0\leq N_L(W)$. Conversely, choose a spherical subset \(I\) with \(L(w_{0,I})=N_L(W)\). By
Lemma \ref{prp-lusztig-coefficients}, we have
\[
N_L(W)=L(w_{0,I})
=\deg f_{w_{0,I},w_{0,I},w_{0,I}}
\le N_L(W)_0.
\]
It follows that $N_L(W)_0=N_L(W)$. This completes the proof of Theorem \ref{mainthm}.
\hfill\qed
\medskip

\bigskip

\noindent
{\textbf{Acknowledgements and Funding Information:}} This work was supported by the National Natural Science Foundation of China (No. 12431002). The second author was supported in part by the YOSTECH Mathematical Discovery Program of Shandong Yostech Technology Co., Ltd., which provided AI model access and computational resources.

\medskip
\noindent
{\textbf{AI Use Declaration:}} During the preparation of this manuscript, the authors used ChatGPT (OpenAI) to assist with exploring possible proof strategies for Proposition \ref{lem-lusztig-extensions}, checking mathematical arguments, and revising parts of the text. The authors independently verified, and developed all mathematical arguments, calculations and take full responsibility for the content of the
manuscript, including the correctness of the results and proofs and the accuracy of the references.

\medskip
\noindent
{\textbf{Competing Interests:}} The authors have no relevant financial or non-financial interests to disclose.


\begin{thebibliography}{99}\frenchspacing

\bibitem{BB}
A.~Bj\"orner, F.~Brenti, \emph{Combinatorics of Coxeter groups}, Graduate Texts in Mathematics, {\bf 231}, 2005, Springer.


\bibitem{CH}
X.~Chen and H.~Hu, \emph{Boundedness of Lusztig's $a$-function for Coxeter groups of finite rank}, Invent. Math., (2026), https://doi.org/10.1007/s00222-026-01453-1.


\bibitem{G}
J.~Gao, \emph{The boundness and lowest two-sided cell of weighted Coxeter groups of rank $3$}, J. Lie Theory, {\bf 32}(2), (2022), 499--518.

\bibitem{GX}
J.~Gao and X.~Xie, \emph{Conjectures P1--P15 for hyperbolic Coxeter groups of rank $3$}, J. Algebra, {\bf 567} (2021), 139--195.

\bibitem{Humphreys}
J.~E.~Humphreys, \emph{Reflection Groups and Coxeter Groups}, Cambridge Studies in Advanced Mathematics, vol.~29, Cambridge University Press, 1990.

\bibitem{LS}
Y.~Li, J.~Shi, \emph{The boundedness of a weighted Coxeter group with non-$3$-edge-labeling graph}, J. Algebra Appl., {\bf 18}(5), (2019), 1950085.

\bibitem{L85}
G.~Lusztig, \emph{Cells in affine Weyl groups}, In: Algebraic Groups and Related Topics (Kyoto/Nagoya, 1983), Adv. Stud. Pure Math., vol. {\bf 6}, North-Holland, Amsterdam, (1985), 255--287.

\bibitem{L87}
G.~Lusztig, \emph{Cells in affine Weyl groups. II}, J. Algebra, {\bf 109}(2), (1987), 536--548.

\bibitem{L03}
G.~Lusztig, \emph{Hecke algebras with unequal parameters}, CRM Monograph Series, vol. {\bf 18}, Am. Math.
Soc., Providence (2003).

\bibitem{L20}
G.~Lusztig, \emph{Open problems on Iwahori-Hecke algebras}, (2020), preprint, arXiv:2006.08535.

\bibitem{SY1}
J.~Shi, G.~Yang, \emph{The weighted universal Coxeter group and some related conjectures of Lusztig}, {J. Algebra}, {\bf 441}, (2015), 678--694.

\bibitem{SY2}
J.~Shi, G.~Yang, \emph{The boundedness of the weighted Coxeter group with complete graph}, Proc. Am. Math. Soc., {\bf 144}(11), (2016), 4573--4581.



%

\bibitem{X12}
N.~Xi, \emph{Lusztig's a-function for Coxeter groups with complete graphs}, Bull. Inst. Math. Acad. Sin.(N.S.), {\bf 7}(1), (2012), 71--90.

\bibitem{xie17}
X.~Xie, \emph{The lowest two-sided cell of a Coxeter group with complete graph}, J. Algebra, {\bf 489}, (2017), 38--58.


\bibitem{xie21}
X.~Xie, \emph{Conjectures P1--P15 for Coxeter groups with complete graph}, Adv. Math., {\bf 379}, (2021), 107565.

\bibitem{Zhou}
P.~Zhou, \emph{Lusztig's a-function for Coxeter groups of rank $3$}, J. Algebra, {\bf 384} (2013), 169--193.



\end{thebibliography}
\end{document}